\RequirePackage{fix-cm}
\documentclass[smallextended]{svjour3}
\smartqed
\usepackage[T1]{fontenc}
\usepackage[english]{babel}
\usepackage{amsmath}
\usepackage{newtxtext,newtxmath}
\usepackage{microtype}
\usepackage{enumitem}
\usepackage{needspace}
\usepackage[a4paper,centering,textwidth=149mm,textheight=242mm]{geometry}
\usepackage[hidelinks,bookmarksnumbered,bookmarksdepth=2,pdfauthor={Max Engelhardt},
  pdftitle={A Finite Cutting-Plane Algorithm for Boolean Optimization}]{hyperref}

\journalname{}
\title{A Finite Cutting-Plane Algorithm for Boolean Optimization}
\author{Max Engelhardt}
\authorrunning{Max Engelhardt}
\institute{University of Technology Nuremberg\\
  \href{mailto:max.engelhardt@utn.de}{max.engelhardt@utn.de}}

\makeatletter
\renewcommand{\maketitle}{%
  \thispagestyle{empty}%
  \hrule height .9pt\medskip
  {\fontsize{15}{18}\selectfont\bfseries\noindent\@title\par}%
  \medskip
  {\bfseries\noindent\@author\par}%
  {\small\noindent\@institute\par}%
  \bigskip
  \begingroup\ProcessRunnHead\endgroup}
\renewcommand{\section}{\@startsection{section}{1}{\z@}%
  {-17pt plus -5pt minus -3pt}{9pt}{\large\bfseries\boldmath}}
\makeatother

\newcounter{algorithm}

\newcommand{\statement}[3]{%
  \par\addvspace{.9\baselineskip}\needspace{4\baselineskip}%
  \refstepcounter{#1}\label{#2}%
  \noindent\textbf{\csname #1name\endcsname~\csname the#1\endcsname.}%
  \enspace\emph{#3}\par\nobreak\smallskip\noindent\ignorespaces}
\newcommand{\algorithmname}{Algorithm}
\newcommand{\algorithmheading}[2]{%
  \par\addvspace{\baselineskip}\needspace{7\baselineskip}%
  \hrule height .7pt\nobreak\smallskip
  \refstepcounter{algorithm}\label{#1}%
  \noindent\textbf{\algorithmname~\thealgorithm.}\enspace\emph{#2}\par
  \nobreak\smallskip\hrule\nobreak\medskip\noindent\ignorespaces}
\newcommand{\finishsteps}{\par\nobreak\medskip\hrule height .7pt\medskip}
\newcommand{\step}[1]{%
  \par\addvspace{.45\baselineskip}\needspace{2.5\baselineskip}%
  \hangindent=1.8em\noindent\makebox[1.8em][l]{\textbf{#1.}}\ignorespaces}
\newcommand{\branch}{\par\nobreak\hangindent=4.5em\noindent\hspace*{3em}}
\newcommand{\lead}[1]{\par\addvspace{.55\baselineskip}\noindent\emph{#1}\enspace\ignorespaces}
\setlist[itemize]{leftmargin=1.5em,label=\textbullet,topsep=.4\baselineskip,
  itemsep=.25\baselineskip,parsep=0pt,partopsep=0pt}
\begin{document}
% Keep references [1]--[10] in the order used in the original manuscript.
\nocite{bowman,chvatal,dantzig,clausecuts,holm,katsirelos,
  cornuejols-li,cornuejols-patil,letchford-lodi,lee}
\maketitle
\begin{abstract}
\noindent
We present a finite, exact cutting-plane algorithm for Boolean optimization using only Clause Cuts.
For a Boolean optimization problem in standard equality form, the Dantzig cut at any fractional basic feasible solution is a Clause Cut.
By encoding the slack of each Clause Cut in binary variables, we retain standard equality form and can use the slack bits in subsequent Clause Cuts.
We prove that identifying slack bits that coincide on all feasible assignments guarantees finite convergence to an optimal integral solution or establishes infeasibility.
For the maximum stable set problem on $K_n$, we can derive the clique inequality in one iteration, although its Chvátal–Gomory rank with respect to the initial LP relaxation can be arbitrarily high.
We further show that strengthening a Clause Cut may weaken the closure.
By adopting $\mathrm{OL}^{3}\mathrm{P}$’s choice of assumptions, we can guarantee that each Clause Cut strictly improves the LP bound.
That strict improvement alone does not imply finite convergence is demonstrated by a counterexample to the completeness claim for $\mathrm{OL}^{3}\mathrm{P}$.
\end{abstract}

\section{Introduction}\label{section:introduction}

In~\cite{clausecuts} we introduced Clause Cuts for MaxSAT problems and proposed two algorithms, the Integral Clause Cuts Algorithm (ICCA) and the Learned Clause Cuts Algorithm (LCCA), for separating them by means of a SAT solver.
In the same paper we gave an example in which even adding \emph{all} Clause Cuts in the original variables leaves the LP relaxation unchanged, which we restate here:

Consider for this the maximum stable set problem on a fully connected conflict graph with $n\geq 3$ nodes.
As the empty set and each singleton are stable sets, every implied clause which is not a tautology must contain at least two negated variables, say $\neg v_i$ and $\neg v_j$.
Hence, the clause already contains the edge clause $(\neg v_i\lor\neg v_j)$, whose clause inequality $x_i+x_j\leq 1$ together with the variable bounds implies the Clause Cut.
Even with all these cuts the LP bound thus remains $n/2$ for an integral optimum of one.

Can we nevertheless obtain a convergent cutting-plane algorithm using Clause Cuts?
Observe that the optimal solution $\bar x_1=\ldots=\bar x_n=1/2$ of the LP relaxation fulfills all the edge inequalities with equality.
For a stable set to fulfill these inequalities with equality as well, we would have to choose exactly one endpoint of each edge, which is impossible already for a triangle.
Hence, for any stable set, at least one of the three edge inequalities of a triangle must have positive slack.
As the slack $s_{ij}=1-x_i-x_j$ of an edge inequality is binary for any stable set, we can express precisely this observation by the clause $(s_{12}\lor s_{13}\lor s_{23})$, whose clause inequality cuts off the above solution.

More generally, no integral feasible solution can fulfill all inequalities active at a fractional basic feasible solution with equality.
How can we exploit this observation underlying Dantzig cuts~\cite{dantzig,bowman} with a SAT solver?
While we can encode the activity of a general linear inequality in CNF, for a bound on a binary variable we can simply supply the corresponding literal as an assumption.
This led us to formulate the clause inequalities, including the Clause Cuts, as equalities using binary slack variables, so that the only inequalities left are variable bounds.
As we will see, identifying slack variables which coincide on all feasible assignments then allows us to prove finite convergence.

\lead{On the origin of the algorithm.} The algorithm presented here was the author's initial finding as a doctoral researcher in 2023 and gave rise to the author's work on Clause Cuts.
Its derivation basically rediscovered the idea underlying Dantzig cuts.
With the assistance of generative AI, the author recently found the missing rank argument in the convergence proof.

\lead{Related work.} In his core-guided MaxSAT algorithm $\mathrm{OL}^{3}\mathrm{P}$, Katsirelos~\cite{katsirelos} likewise uses the counting variables introduced for one core in subsequent cores.
To derive these cores he fixes the variables with nonzero reduced costs in an optimal dual solution to their respective bounds.
By complementary slackness these bounds are active in \emph{every} optimal LP solution, so that a satisfying assignment fulfilling the assumptions is optimal, while an unsatisfiable core yields a cut strictly improving the LP bound.

\needspace{8\baselineskip}
\section{Theoretical basics and definitions}\label{section:definitions}

\statement{definition}{definition:literals}{Literals, clauses and assignments}
Let $\mathbb B:=\{0,1\}$ and let $V:=\{v_1,\ldots,v_n\}$ be a finite set of binary variables.
The set of \emph{literals} of $V$ is
\[
\mathfrak L(V):=V\cup\{\neg v\mid v\in V\},
\qquad \forall v\in V:\ \neg\neg v=v.
\]
A \emph{clause} $C\subseteq\mathfrak L(V)$ is identified with the logical expression $\bigvee_{l\in C}l$, a \emph{conjunctive normal form} (CNF) $\varphi\subseteq 2^{\mathfrak L(V)}$ with the logical expression $\bigwedge_{C\in\varphi}C$.

For a vector $x\in\mathbb R^n$ indexed by $V$ we write
\[
\begin{aligned}
x(v_i)&:=x_i,\\
x(\neg v_i)&:=1-x_i,\\
x(C)&:=\sum_{l\in C}x(l).
\end{aligned}
\]
We call an \emph{assignment} $x\in[0,1]^n$ \emph{integral} iff $x\in\mathbb B^n$ and \emph{fractional} otherwise.
We further write
\[
\mathfrak L_0(x):=\{l\in\mathfrak L(V)\mid x(l)=0\}, \quad
\mathfrak L_1(x):=\{l\in\mathfrak L(V)\mid x(l)=1\}.
\]
Observe that for $x\in\mathbb B^n$ we have
\[
\begin{aligned}
x\models C
&\iff C\cap\mathfrak L_1(x)\neq\emptyset\\
&\iff x(C)\geq1.
\end{aligned}
\]

\statement{definition}{definition:cuts}{Clause inequalities and Clause Cuts}
Let $C\subseteq\mathfrak L(V)$.
We call $x(C)\geq1$ the \emph{clause inequality} of $C$.
Given a set $\mathcal S\subseteq\mathbb B^n$ of feasible assignments, we call it a \emph{Clause Cut} for $\mathcal S$ iff
\[
\forall x\in\mathcal S:\ x(C)\geq1.
\]
A Clause Cut \emph{cuts off} an assignment $\bar x\in[0,1]^n$ iff $\bar x(C)<1$.

For a CNF $\varphi$ on $V$ and $\mathcal S=\{x\in\mathbb B^n\mid x\models\varphi\}$ we thus have
\[
\varphi\models C
\iff
\varphi \land \bigwedge_{l \in C}\neg l \in\mathrm{UNSAT}
\iff
\forall x\in\mathcal S:\ x(C)\geq1.
\]

\statement{definition}{definition:formulation}{Problem formulation}
Given a matrix $A\in\mathbb Z^{m\times n}$, a vector $b\in\mathbb Z^m$ and a cost vector $c\in\mathbb Z^n$, we are interested in solving
\[
\min_{x\in\mathcal S} c^\top x,\qquad
\mathcal S:=\{x\in\mathbb B^n\mid Ax=b\}.
\tag{1}\label{equation:problem}
\]
With $\varphi$ we denote a CNF such that $\forall x \in \mathbb B^n:x \models \varphi \iff x \in \mathcal S$.
When encoding $\varphi$ in a SAT solver, an extended CNF $\psi$ using auxiliary variables might be used, such that $\forall x \in \mathbb B^n: (\exists x' \in \mathbb B^{n'}: (x, x') \models \psi) \iff x \in \mathcal S$.

To bring an LP or a MILP into standard equality form, we may replace each linear inequality by an equality using a nonnegative slack variable.
As the slack in a binary problem (with integral data) is finite, we can do the same for a binary problem by only using additional binary variables.

In particular, we can apply this observation to each of the clause inequalities $x(C)\geq1$ of a given CNF.
More generally, we may start with an arbitrary system of pseudo-Boolean constraints and supply these constraints directly to a pseudo-Boolean solver.
For ease of exposition, we shall work with CNFs and SAT solvers and point out the differences where they arise.

\needspace{13\baselineskip}
\section{A Clause Cut that always exists}\label{section:existence}

In \textquotedbl{}Introducing Clause Cuts\textquotedbl{} we demonstrated that neither the ICCA nor the LCCA is a complete separation algorithm for Clause Cuts.
Even more so, in general no separating Clause Cuts might exist at all.
However, it would be interesting to be able to always separate a Clause Cut with the ICCA when an LP solution is fractional.
Let us thus consider the LP relaxation of \eqref{equation:problem}.
As it turns out, fractional basic LP solutions will provide enough structure for that.

\statement{definition}{definition:lp}{LP Relaxation}
\[
P:=\{x\in[0,1]^n\mid Ax=b\}.
\]

\statement{proposition}{proposition:existence}{Existence of a Clause Cut}
Let $\bar x$ be a fractional basic feasible solution of $P$.
Then $x(\mathfrak L_0(\bar x))\geq 1$ is a Clause Cut that cuts off $\bar x$.

\lead{Proof.} The only inequalities of $P$ are the variable bounds, $x(l)\geq 0$ and $x(\neg l)\geq 0$.
For each $l\in\mathfrak L(V)$ we have
\[
x(l)\geq0\text{ is active at }\bar x
\iff \bar x(l)=0
\iff l\in\mathfrak L_0(\bar x).
\]
As $\bar x$ is a basic feasible solution, $Ax=b$ and the variable bounds active at $\bar x$ determine $\bar x$ uniquely.
Hence,
\[
\begin{aligned}
&\{x\in P\mid \forall l \in  \mathfrak L_0(\bar x): x(l)=0\}=\{\bar x\}\\
\overset{\mathcal S=P \cap \mathbb B^n}{\implies{}}&
\{x\in\mathcal S\mid \forall l \in  \mathfrak L_0(\bar x): x(l)=0\}
=\{\bar x\}\cap\mathbb B^n
\overset{\bar x\notin\mathbb B^n}{=}\emptyset\\
\iff{}&
\left(\varphi \land\bigwedge_{l\in\mathfrak L_0(\bar x)}\neg l\right)\in\mathrm{UNSAT}.
\end{aligned}
\]
This shows that $x( \mathfrak L_0(\bar x)) \geq 1$ is a Clause Cut.
Finally, we consider
\[
\bar x(\mathfrak L_0(\bar x))
=\sum_{l \in\mathfrak L_0(\bar x)}\bar x( l)
=\sum_{l \in \mathfrak L_0(\bar x)}0=0 < 1. \quad \quad \square
\]
\lead{Remark.} The Clause Cut $\sum_{l\in\mathfrak L_0(\bar x)}x( l)\geq1$ is a Dantzig-style cut~\cite{dantzig,bowman} for the Boolean problem \eqref{equation:problem}.
For a basis associated with $\bar x$, the Dantzig cut sums the slacks of the variable bounds corresponding to the nonbasic variables.
In Proposition~\ref{proposition:existence} we instead sum the slacks of all variable bounds active at $\bar x$.
These cuts coincide if $\bar x$ is nondegenerate.
In the case of degeneracy, the former may be strictly stronger.

An issue that comes with naively adding the Clause Cut to the problem is that the problem is no longer in the form of \eqref{equation:problem}.
We shall thus reformulate and add Clause Cuts in the following way:

\statement{definition}{definition:encoding}{Slack encoding}
Let $C\subseteq\mathfrak L(V)$ and $k:=|C|\geq1$.
For $x\in[0,1]^n$ the slack of the clause inequality $x(C)\geq1$ is
\[
s_C(x):=x(C)-1.
\]
It holds that $s_C(x)\leq k-1$.
For a pseudo-Boolean inequality with integral coefficients and integral right-hand side we may use its slack in place of $x(C)-1$ and any nonnegative integral upper bound on this slack in place of $k-1$.
We retain the equalities of the original system.

Let $\boldsymbol\beta:=(\beta_1,\ldots,\beta_q)^\top$ be a vector of new binary variables, $s:\mathbb R^q\to\mathbb R$ an affine function with integer coefficients and $B\boldsymbol\beta=d$ a possibly empty system of linear equalities with integer coefficients.

We call
\[
\begin{aligned}
s_C(x)&=s(\boldsymbol\beta),\\
B\boldsymbol\beta&=d,\\
\boldsymbol\beta&\in\mathbb B^q
\end{aligned}
\]
a \emph{slack encoding} of $C$ and $\beta_1,\ldots,\beta_q$ the \emph{slack bits} of $C$ iff
\[
\begin{aligned}
&\forall t\in\{0,\ldots,k-1\}\ \exists!\,\boldsymbol\beta\in\mathbb B^q:
&&B\boldsymbol\beta=d\ \land\ s(\boldsymbol\beta)=t,\\[4pt]
&\forall\boldsymbol\beta\in[0,1]^q:
&&B\boldsymbol\beta=d\implies s(\boldsymbol\beta)\geq0.
\end{aligned}
\]
\needspace{5\baselineskip}
These two requirements have the following consequences:
\begin{itemize}
\item The first guarantees that every integral assignment satisfying $C$ uniquely determines all slack bits.
We will exploit this uniqueness in the convergence proof.
\item The second guarantees that the clause inequality holds in the slack-encoded LP relaxation as well.
\end{itemize}

Observe that we obtain
\[
\forall x\in[0,1]^n:\quad
x(C)\geq1
\iff
\exists\boldsymbol\beta\in[0,1]^q:
\quad B\boldsymbol\beta=d\land s_C(x)=s(\boldsymbol\beta).
\]
Indeed, the reverse implication follows immediately from the second requirement.
For the forward implication, the first requirement and convexity yield
\[
[0,k-1]\subseteq
\{s(\boldsymbol\beta)\mid\boldsymbol\beta\in[0,1]^q,\ B\boldsymbol\beta=d\}.
\]
Hence, we need no additional requirement concerning the representability of fractional slack values.

\needspace{9\baselineskip}
\medskip\noindent\textbf{Two possible slack encodings.} We may, for instance, use either of the following two representations:
\begin{itemize}
\item \emph{Binary variant.} Let $q:=\lceil\log_2 k\rceil$, $\boldsymbol\beta=(b_0,\ldots,b_{q-1})^\top$.
Put
\[
s(\boldsymbol\beta):=\sum_{j=0}^{q-1}2^j b_j.
\tag{2}\label{equation:binary}
\]
\item \emph{One-hot variant.} Let $q:=k$, $\boldsymbol\beta=(h_0,\ldots,h_{k-1})^\top$.
Put
\[
s(\boldsymbol\beta):=\sum_{j=0}^{k-1}j h_j,\qquad
\sum_{j=0}^{k-1} h_j=1.
\tag{3}\label{equation:one-hot}
\]
\end{itemize}

On integral assignments \eqref{equation:one-hot} yields $h_j=1\iff s_C(x)=j$.
For $k=1$ the sum in \eqref{equation:binary} is empty.

\section{A finite cutting-plane algorithm}\label{section:algorithm}

Is it possible to apply Proposition~\ref{proposition:existence} repeatedly?
Observe that by adding a Clause Cut by means of a slack encoding we again obtain a problem of the form \eqref{equation:problem}.
This allows the application of Proposition~\ref{proposition:existence} by using the slack bits of one Clause Cut in subsequent Clause Cuts.

It might not be necessary to introduce a new variable for each slack bit, as it is possible that a slack bit attains precisely the same value as an already existing variable on every integral feasible assignment.
We may then simply substitute the slack bit by this variable.
As a matter of fact, this observation will become crucial for finite termination.

\algorithmheading{algorithm:finite}{A finite cutting-plane algorithm}
\textbf{Input.} A problem $I$ of the form \eqref{equation:problem}.
\par\noindent \textbf{Output.} An optimal solution of $I$ or \textbf{infeasible}.

\step{0} Set $t:=0$ and
\[
V_0:=\text{variables in }I,\qquad A_0:=A,\qquad b_0:=b,\qquad c_0:=c.
\]
In each iteration we consider the problem
\[
\begin{aligned}
I_t:\qquad \min_{x_t}\quad &c_t^\top x_t\\
\text{s.t.}\quad &A_t x_t=b_t,\\
&x_t\in\mathbb B^{|V_t|}.
\end{aligned}
\]
Let $\mathcal S_t$, $\varphi_t$ and $P_t$ be defined for $I_t$ as in Definitions~\ref{definition:formulation} and~\ref{definition:lp}.

\step{1} If $P_t=\emptyset$, return \textbf{infeasible}.
Otherwise, determine a basic feasible solution
\[
\bar x_t\in\arg\min_{x_t\in P_t}c_t^\top x_t.
\]
\step{2} If $\bar x_t\in\mathbb B^{|V_t|}$, return $\bar x_t|_{V_0}$.
Otherwise, choose a Clause Cut $x_t(C_t)\geq1$ for $\mathcal S_t$ with $\bar x_t(C_t)<1$.
If $C_t=\emptyset$, return \textbf{infeasible}.

\step{3} Choose a slack encoding
\[
\begin{aligned}
s_{C_t}(x_t)&=s(\boldsymbol\beta),\\
B\boldsymbol\beta&=d,\\
\boldsymbol\beta&=(\beta_1,\ldots,\beta_q)^\top\in\mathbb B^q
\end{aligned}
\]
for the Clause Cut $x_t(C_t)\geq 1$.
Let $\varphi_{C_t}$ denote a CNF with auxiliary variables $\mathbf u$ such that for all $x_t\in\mathbb B^{|V_t|}$ and $\boldsymbol\beta\in\mathbb B^q$ we have
\[
\begin{aligned}
(\exists\mathbf u:\ (x_t,\boldsymbol\beta,\mathbf u)\models\varphi_{C_t})
\iff{}&
x_t\models\varphi_t\\
&{}\land s_{C_t}(x_t)=s(\boldsymbol\beta)\\
&{}\land B\boldsymbol\beta=d.
\end{aligned}
\]
\step{4} Set $V_{t+1}:=V_t$.
For $i=1,\ldots,q$:
\branch If $\varphi_{C_t} \models \beta_i \lor \varphi_{C_t} \models \neg \beta_i$, then eliminate $\beta_i$ from the slack encoding.
\branch Else if $\exists l\in\mathfrak L(V_{t+1}): \varphi_{C_t} \models (\beta_i=l)$, then substitute $\beta_i$ by $l$ in the slack encoding.
\branch Else, set $V_{t+1}\gets V_{t+1}\cup\{\beta_i\}$.
\step{5} Let
\[
y_t:=(\beta_{i_1},\ldots,\beta_{i_{r_t}})^\top
\]
be the vector of slack bits of $\boldsymbol\beta$ remaining after substitution, i.e.,
\[
\{\beta_{i_1},\ldots,\beta_{i_{r_t}}\}
=V_{t+1}\setminus V_t,
\qquad i_1<\ldots<i_{r_t}.
\]
Write the equalities obtained from the slack encoding
\[
\begin{aligned}
s_{C_t}(x_t)&=s(\boldsymbol\beta),\\
B\boldsymbol\beta&=d
\end{aligned}
\]
after the substitutions in Step~4 as
\[
D_tx_t+E_ty_t=f_t.
\]
Then set
\[
\begin{aligned}
x_{t+1}&:=
\begin{pmatrix}x_t\\y_t\end{pmatrix},
&
A_{t+1}&:=
\begin{pmatrix}
A_t&0\\
D_t&E_t
\end{pmatrix},\\[6pt]
b_{t+1}&:=
\begin{pmatrix}b_t\\f_t\end{pmatrix},
&
c_{t+1}&:=
\begin{pmatrix}c_t\\0\end{pmatrix}.
\end{aligned}
\]
\step{6} Set $t\gets t+1$ and go to Step~1.

\finishsteps

Can we always perform Steps~1 and 2?
As $P_t$ is a polytope, we have
\[
P_t\neq\emptyset
\implies
\exists\text{ an optimal basic feasible solution of }P_t.
\]
\lead{Remark.} Observe that even if $A_0$ has full row rank, the substitutions in Step~4 may introduce linearly dependent rows in $A_{t+1}$.
Strictly speaking, when determining a basis in Step~1, we thus have to restrict the system $A_tx_t=b_t$ to a maximal linearly independent set of rows of $A_t$, having first verified consistency of the system.
Whenever we consider a dual solution, we assign zero to the dual variables of the omitted equalities.

For any such optimal basic feasible solution $\bar x_t$ we have
\[
\begin{aligned}
\bar x_t\in\mathbb B^{|V_t|}
&\implies \bar x_t\in\arg\min_{x_t\in\mathcal S_t}c_t^\top x_t,\\
\bar x_t\notin\mathbb B^{|V_t|}
&\overset{\text{Proposition 1}}{\implies}
\underbrace{\varphi_t\models\mathfrak L_0(\bar x_t)
\quad\land\quad
\bar x_t(\mathfrak L_0(\bar x_t))<1}_{\text{Step 2 with }C_t=\mathfrak L_0(\bar x_t)}.
\end{aligned}
\]
So the algorithm can always be executed.
We are now going to look into its termination.

\section{Finite convergence and exactness}\label{section:convergence}

The algorithm proposed here can always be executed, as long as the basic solution is fractional.
We will now prove finite exact convergence, by showing that the number of slack bits introduced is finite, and by a rank argument showing a strictly increasing rank of the constraint system.

\subsection{Slack bits as Boolean functions of the original variables}\label{section:functions}

Consider the first Clause Cut we add in Algorithm~\ref{algorithm:finite}.
Given an assignment $x_0\in\mathcal S_0$, we know the slack of this Clause Cut and thus, by Definition~\ref{definition:encoding}, the value of each of its slack bits.
Hence, each slack bit is a Boolean function of the original variables.
We show that the same holds for the slack bits of subsequent Clause Cuts, even though they may themselves contain previously introduced slack bits.

\statement{proposition}{proposition:extension}{Unique extension of feasible assignments}
For each problem $I_t$ obtained in Algorithm~\ref{algorithm:finite} we have
\[
\begin{aligned}
&\forall x_0\in\mathcal S_0\ \exists!\,x_t\in\mathcal S_t:
\quad x_t|_{V_0}=x_0,\\
&\forall x_t\in\mathcal S_t:
\quad x_t|_{V_0}\in\mathcal S_0.
\end{aligned}
\]
\lead{Proof.} We proceed by induction on $t$.
For $t=0$ both statements hold trivially.
Suppose they hold for $t$ and consider the Clause Cut $x_t(C_t)\geq1$ chosen in Step~2.
As
\[
\forall x_t\in\mathcal S_t:
\quad s_{C_t}(x_t)\in\{0,\ldots,|C_t|-1\},
\]
we obtain by Definition~\ref{definition:encoding}
\[
\forall x_t\in\mathcal S_t\
\exists!\,\boldsymbol\beta\in\mathbb B^q:
\quad
\begin{aligned}
s_{C_t}(x_t)&=s(\boldsymbol\beta),\\
B\boldsymbol\beta&=d.
\end{aligned}
\]
As all substitutions in Step~4 are implied by $\varphi_{C_t}$, we thus have
\[
\forall x_t\in\mathcal S_t\
\exists!\,y_t\in\mathbb B^{r_t}:
\quad D_tx_t+E_ty_t=f_t.
\]
By Step~5 we have
\[
\begin{aligned}
\begin{pmatrix}x_t\\y_t\end{pmatrix}
\in\mathcal S_{t+1}
\iff{}&
x_t\in\mathcal S_t\\
&{}\land y_t\in\mathbb B^{r_t}\\
&{}\land D_tx_t+E_ty_t=f_t.
\end{aligned}
\]
Both statements now follow from the induction hypothesis.~$\square$

\subsection{Finiteness of the number of variables in the algorithm}\label{section:variables}

We will now show that the number of variables used in the algorithm is bounded over all iterations.

\statement{proposition}{proposition:variables}{Finiteness of the number of variables}
For each problem $I_t$ obtained in Algorithm~\ref{algorithm:finite} we have
\[
|V_t|<|V_0|+2^{|\mathcal S_0|}.
\]
\lead{Proof.}
Consider two distinct slack bits $u,v\in V_t\setminus V_0$ and suppose that $u$ was introduced before $v$.
By Proposition~\ref{proposition:extension} we may associate with each variable $v\in V_t$ a Boolean function
\[
\begin{aligned}
f_v:\mathcal S_0&\to\mathbb B,\\
x_0&\mapsto x_t(v),
\end{aligned}
\]
where $x_t$ is the unique extension of $x_0$ to an assignment in $\mathcal S_t$.
As we retain all previous equalities, this function remains unchanged in subsequent iterations.

If $f_u=f_v$, we would have substituted $u$ for $v$ in Step~4 when considering $v$.
Hence,
\[
\forall u,v\in V_t\setminus V_0:
\quad u\neq v\implies f_u\neq f_v.
\]
As there are precisely $2^{|\mathcal S_0|}$ Boolean functions on $\mathcal S_0$ and we further eliminate fixed slack bits in Step~4, we obtain
\[
|V_t\setminus V_0|<2^{|\mathcal S_0|}.
\qquad\square
\]

\subsection{Strict increase of the rank}\label{section:rank-increase}

Now we have shown that the total number of slack bits introduced to the linear system stays finite.
We may, however, add a Clause Cut for which we substitute all slack bits in Step~4.
Thus, we will now bound the total number of Clause Cuts we add.

Consider for this the system of linear equalities obtained in Step~5,
\[
\underbrace{
\begin{pmatrix}
A_t&0\\
D_t&E_t
\end{pmatrix}}_{A_{t+1}}
\underbrace{
\begin{pmatrix}
x_t\\y_t
\end{pmatrix}}_{x_{t+1}}
=
\underbrace{
\begin{pmatrix}
b_t\\f_t
\end{pmatrix}}_{b_{t+1}}.
\]
Observe that the first system $(A_t, 0)(x_t^\top, y_t^\top)^\top=b_t$ of equalities is fulfilled by any extension of $\bar x_t$.
However, can the same hold for the second system of equalities?

\statement{proposition}{proposition:rank-increase}{Strict increase of the rank}
For any two consecutive problems $I_t$ and $I_{t+1}$ obtained in Algorithm~\ref{algorithm:finite} we have
\[
P_{t+1}\neq\emptyset
\implies
\operatorname{rank}(A_{t+1})
\geq\operatorname{rank}(A_t)+1.
\]
\lead{Proof.} Let $P_{t+1}\neq\emptyset$.
We first show that there is no extension $y_t$ such that
\[
\begin{pmatrix}\bar x_t\\y_t\end{pmatrix}\in P_{t+1}.
\]
For this, consider any
\[
\begin{pmatrix}x_t\\y_t\end{pmatrix}\in P_{t+1}.
\]
We can reinsert the constants and literals substituted in Step~4 to obtain a vector $\boldsymbol\beta\in[0,1]^q$ fulfilling
\[
\begin{aligned}
s_{C_t}(x_t)&=s(\boldsymbol\beta),\\
B\boldsymbol\beta&=d.
\end{aligned}
\]
Hence,
\[
x_t(C_t)
=1+s(\boldsymbol\beta)
\overset{\text{Definition 5}}{\geq}1.
\]
As $\bar x_t(C_t)<1$, we thus have
\[
\forall y_t\in[0,1]^{r_t}:\begin{pmatrix}\bar x_t\\ y_t \end{pmatrix}
\notin P_{t+1}.
\tag{4}\label{equation:no-extension}
\]
Suppose now that
\[
\operatorname{rank}(A_{t+1})
=\operatorname{rank}(A_t).
\]
Then every row of $\begin{pmatrix}D_t&E_t\end{pmatrix}$ is a linear combination of the rows of $\begin{pmatrix}A_t&0\end{pmatrix}$.
Hence, there exists a matrix $\Lambda$ such that
\[
\begin{pmatrix}D_t&E_t\end{pmatrix}
=\Lambda\begin{pmatrix}A_t&0\end{pmatrix}.
\]
As $P_{t+1}\neq\emptyset$, the same linear combinations hold for the right-hand sides, i.e.,
\[
f_t=\Lambda b_t.
\]
However, this allows us to show that $(\bar x_t^\top, 0)^\top \in P_{t+1}$:
\[
\begin{aligned}
A_{t+1}
\begin{pmatrix}\bar x_t\\0\end{pmatrix}
&=
\begin{pmatrix}
A_t\bar x_t\\
\Lambda A_t\bar x_t
\end{pmatrix}\\[4pt]
&=
\begin{pmatrix}
b_t\\
\Lambda b_t
\end{pmatrix}
=b_{t+1},
\end{aligned}
\]
contradicting \eqref{equation:no-extension}.~$\square$

\subsection{Finite convergence and exactness}\label{section:exactness}

We can now show that our algorithm converges in a finite number of steps to an optimal integral assignment.

\statement{theorem}{theorem:convergence}{Finite convergence and exactness}
Algorithm~\ref{algorithm:finite} terminates after adding at most
\[
|V_0|+2^{|\mathcal S_0|}
-\operatorname{rank}(A_0)
\]
Clause Cuts and returns an optimal solution of $I$ or \textbf{infeasible} iff $\mathcal S_0=\emptyset$.

\lead{Proof.} Suppose we have added $t\geq1$ Clause Cuts.
As we have to solve the LP relaxation of $I_i$ before adding the next Clause Cut, we have
\[
\forall i\in\{0,\ldots,t-1\}:
\quad P_i\neq\emptyset.
\]
Hence,
\[
\begin{aligned}
\operatorname{rank}(A_0)+t-1
&\overset{\text{Proposition 4}}{\leq}
\operatorname{rank}(A_{t-1})\\
&\leq |V_{t-1}|\\
&\overset{\text{Proposition 3}}{<}
|V_0|+2^{|\mathcal S_0|}.
\end{aligned}
\]
As $t$ is integral, the claimed bound follows.

It remains to show that the algorithm returns the desired result.
If we return \textbf{infeasible} in Step~1 or Step~2, we have
\[
P_t=\emptyset
\quad\lor\quad
\varphi_t\models\emptyset
\implies
\mathcal S_t=\emptyset
\overset{\text{Proposition 2}}{\implies}
\mathcal S_0=\emptyset.
\]
Otherwise, we return $\bar x_t|_{V_0}$ in Step~2.
As $\bar x_t$ is an integral optimal solution of the LP relaxation and the cost coefficients of all newly introduced variables are zero, we obtain
\[
\begin{aligned}
c_0^\top(\bar x_t|_{V_0})
&=c_t^\top\bar x_t\\
&=\min_{x_t\in\mathcal S_t}c_t^\top x_t\\
&\overset{\text{Proposition 2}}{=}
\min_{x_0\in\mathcal S_0}c_0^\top x_0. \quad \quad \square
\end{aligned}
\]

\section{Closures and Chvátal–Gomory Rank}\label{section:closures}

We have shown that Algorithm~\ref{algorithm:finite} terminates after finitely many iterations.
How strong are the inequalities we can derive in a single iteration?

Consider for this the Clause Cut of Proposition~\ref{proposition:existence}.
As we will see, its Chvátal–Gomory rank with respect to the current LP relaxation is one.
However, we introduce slack bits in Step~3 of Algorithm~\ref{algorithm:finite} and perform substitutions in Step~4 of Algorithm~\ref{algorithm:finite}, which might substantially alter the behavior.

\subsection{Closure and Rank}\label{section:rank}

A standard way to compare families of cuts independently of the cost vector is to compare their \href{https://doi.org/10.1016/S0167-6377(00)00067-5}{\emph{elementary closures}}~\cite{cornuejols-li}.
Let us thus consider all fractional basic feasible solutions of $P_t$ in Step~2 of Algorithm~\ref{algorithm:finite} (cf. \href{https://arxiv.org/pdf/2609.02038\#page=21}{Cornuéjols and Patil}~\cite[(72)]{cornuejols-patil} for Dantzig cuts).

\statement{definition}{definition:closure}{Closure}
For each clause length $k\geq1$ fix a slack encoding as in Definition~\ref{definition:encoding} and index $s,B,d$ and $q$ from the encoding by $k$.
Further, fix a Clause Cut generation rule independent of the cost vector.
For each fractional basic feasible solution $\bar x_t$ of $P_t$ the rule returns a family
\[
\emptyset\neq\mathcal C_t(\bar x_t)
\subseteq\{C\subseteq\mathfrak L(V_t)\mid\varphi_t\models C\ \land\ \bar x_t(C)<1\}.
\]
With $\operatorname{vert}(P_t)$ denoting the set of vertices of $P_t$, put
\[
\mathcal C_t:=
\bigcup_{\bar x_t\in\operatorname{vert}(P_t)\setminus\mathbb B^{|V_t|}}
\mathcal C_t(\bar x_t).
\]
If $\mathcal C_t=\emptyset$, put $\mathcal E(P_t):=P_t$.
If $\emptyset\in\mathcal C_t$, put $\mathcal E(P_t):=\emptyset$.

Otherwise, for each $C\in\mathcal C_t$ let $\boldsymbol\beta_C\in\mathbb B^{q_{|C|}}$ be a vector of new slack bits.
We first consider the system of linear equalities
\[
\begin{aligned}
&A_tx_t=b_t,\\[4pt]
&\forall C\in\mathcal C_t:\qquad
\begin{aligned}
s_C(x_t)&=s_{|C|}(\boldsymbol\beta_C),\\
B_{|C|}\boldsymbol\beta_C&=d_{|C|}.
\end{aligned}
\end{aligned}
\]
As $C\subseteq\mathfrak L(V_t)$ for each $C\in\mathcal C_t$, we may thus perform Step~3 of Algorithm~\ref{algorithm:finite} for all Clause Cuts before performing any substitution in Step~4 of Algorithm~\ref{algorithm:finite}.

Observe that two slack bits of different Clause Cuts may coincide on every feasible assignment.
For each $C\in\mathcal C_t$ let $\varphi_C$ denote the CNF introduced in Step~3 of Algorithm~\ref{algorithm:finite} with new auxiliary variables $\mathbf u_C$.
Fix the order of the slack bits and of the literals and put
\[
q:=\sum_{C\in\mathcal C_t}q_{|C|},
\qquad
\boldsymbol\beta:=(\boldsymbol\beta_C)_{C\in\mathcal C_t},
\qquad
\varphi_{\mathcal C_t}:=\bigwedge_{C\in\mathcal C_t}\varphi_C.
\]
If $q>0$ and $\varphi_{\mathcal C_t}\in\mathrm{UNSAT}$, put $\mathcal E(P_t):=\emptyset$.
Otherwise, we now apply Step~4 of Algorithm~\ref{algorithm:finite} to $\boldsymbol\beta$ with $\varphi_{\mathcal C_t}$ in place of $\varphi_{C_t}$.

As in Step~5 of Algorithm~\ref{algorithm:finite}, let $y_t$ be the vector of remaining slack bits.
For each $C\in\mathcal C_t$ write the linear equalities obtained from the slack encoding of $C$ after the substitutions as
\[
D_{t,C}x_t+E_{t,C}y_t=f_{t,C}.
\]
We call
\[
\mathcal E(P_t):=
\left\{
\begin{pmatrix}x_t\\y_t\end{pmatrix}\in[0,1]^{|V_{t+1}|}
\ \middle|\
\begin{aligned}
&A_tx_t=b_t,\\
&\forall\bar x_t\in\operatorname{vert}(P_t)\setminus\mathbb B^{|V_t|}
\ \forall C\in\mathcal C_t(\bar x_t):\\
&\qquad D_{t,C}x_t+E_{t,C}y_t=f_{t,C}
\end{aligned}
\right\}
\]
the \emph{closure} of $P_t$.
As in Step~5 of Algorithm~\ref{algorithm:finite}, we write this system of linear equalities as $A_{t+1}x_{t+1}=b_{t+1}$.

Starting with $P_0$ as in Algorithm~\ref{algorithm:finite}, we call $P_t:=\mathcal E^t(P_0)$ the \emph{$t$-th closure} of $P_0$, where
\[
\mathcal E^0(P_0):=P_0,\qquad \mathcal E^{t+1}(P_0):=\mathcal E(P_t).
\]
For $\mathcal E_{\mathrm{naive}}$ we take the Clause Cut of Proposition~\ref{proposition:existence}, i.e.,
\[
\mathcal C_t(\bar x_t):=\{\mathfrak L_0(\bar x_t)\}.
\]
We suppress the choice of slack encoding, e.g., \eqref{equation:binary} or \eqref{equation:one-hot}, in the notation.

\statement{definition}{definition:rank}{Rank}
Let $a\in\mathbb R^{|V_0|}$ and $\beta\in\mathbb R$ with $\forall x_0\in\mathcal S_0:\ a^\top x_0\leq\beta$.
The \emph{rank} of $a^\top x_0\leq\beta$ with respect to $P_0$ and $\mathcal E$ is
\[
\min\{t\in\mathbb N_0\mid
\forall x_t\in\mathcal E^t(P_0):\ a^\top(x_t|_{V_0})\leq\beta\}.
\]
The \emph{rank} of $P_0$ with respect to $\mathcal E$ is
\[
\operatorname{rank}_{\mathcal E}(P_0):=
\min\{t\in\mathbb N_0\mid
\operatorname{proj}_{V_0}\mathcal E^t(P_0)=\operatorname{conv}(\mathcal S_0)\}.
\]
Both ranks are finite.
Each $x_t\in\mathcal S_t$ uniquely determines all new slack bits, so Propositions~\ref{proposition:extension} and~\ref{proposition:variables} apply to entire rounds.
A single $C\in\mathcal C_t(\bar x_t)$ suffices for \eqref{equation:no-extension}.
Hence
\[
\mathcal C_t\neq\emptyset\ \land\ P_{t+1}\neq\emptyset
\overset{\text{Proposition 4}}{\implies}
\operatorname{rank}(A_{t+1})>\operatorname{rank}(A_t).
\]
As in Theorem~\ref{theorem:convergence} we eventually obtain
\[
\mathcal C_t=\emptyset
\implies P_t=\operatorname{conv}(\mathcal S_t)
\overset{\text{Proposition 2}}{\implies}
\operatorname{proj}_{V_0}P_t=\operatorname{conv}(\mathcal S_0).
\]

\subsection{Chvátal–Gomory Rank of the Clause Cut of Proposition 1}\label{section:cg-rank}

Let $Q\subseteq\mathbb R^p$ be a polytope.
The \href{https://doi.org/10.1016/0012-365X(73)90167-2}{\emph{Chvátal--Gomory closure}}~\cite{chvatal} of $Q$ is
\[
\operatorname{CG}(Q):=
Q\cap
\bigcap_{\substack{a\in\mathbb Z^p,\ \beta\in\mathbb R\\
\forall y\in Q:\ a^\top y\leq\beta}}
\{x\in\mathbb R^p\mid a^\top x\leq\lfloor\beta\rfloor\}.
\]
As in Definition~\ref{definition:closure}, put
\[
\operatorname{CG}^0(Q):=Q,\qquad
\operatorname{CG}^{t+1}(Q):=\operatorname{CG}(\operatorname{CG}^t(Q)).
\]
Let $a\in\mathbb R^p$ and $\beta\in\mathbb R$ with $\forall x\in Q\cap\mathbb Z^p:\ a^\top x\leq\beta$.
The \emph{Chvátal–Gomory rank} (CG rank) of $a^\top x\leq\beta$ with respect to $Q$ is
\[
\min\{t\in\mathbb N_0\mid
\forall x\in\operatorname{CG}^t(Q):\ a^\top x\leq\beta\}.
\]
\lead{Remark.} Let $\bar x$ be a fractional basic feasible solution of $P$ in Definition~\ref{definition:lp} and $C:=\mathfrak L_0(\bar x)$.
Then $x(C)\geq1$ has CG rank one with respect to $P$.

\lead{Proof.} Choose $v\in V$ with $0<\bar x(v)<1$.
The system $Ax=b$, $x(l)=0$ for $l\in C$, has full column rank as it determines $\bar x$ uniquely.
Expressing $x(v)$ as a linear combination of the left-hand sides gives, for some $\lambda\in\mathbb R^C$,
\[
\forall x\in P:\qquad x(v)+\sum_{l\in C}\lambda_l x(l)=\bar x(v).
\]
As $x(l)\geq0$, we obtain on $P$ (cf. \href{https://www.lancaster.ac.uk/staff/letchfoa/articles/2002-Gomory.pdf\#page=2}{Letchford and Lodi}~\cite[Proposition~2]{letchford-lodi}, with multipliers $1$ and $-1$)
\[
\begin{aligned}
x(v)+\sum_{l\in C}\lfloor\lambda_l\rfloor x(l)&\leq\bar x(v),\\
x(v)+\sum_{l\in C}\lceil\lambda_l\rceil x(l)&\geq\bar x(v).
\end{aligned}
\]
The left-hand sides have integral coefficients and integral constant terms.
Rounding the right-hand sides to $0$ and $1$, respectively, and subtracting gives
\[
\forall x\in\operatorname{CG}(P):\quad
x(C)\geq\sum_{l\in C:\,\lambda_l\notin\mathbb Z}x(l)\geq1.
\]
As $\bar x(C)=0$, the CG rank is one.~$\square$

By Definition~\ref{definition:encoding} every $x\in\operatorname{CG}(P)$ thus has an extension to the separate slack bits of all these Clause Cuts simultaneously.
The substitutions in Step~4 of Algorithm~\ref{algorithm:finite} may preclude any such extension.

\subsection{Clique Inequalities in One Iteration}\label{section:clique}

Let us return to the maximum stable set problem on $K_n=(U,E)$, $n\geq3$.
With $m:=\binom n2$ and $V_0:=U\cup\{s_e\mid e\in E\}$ its LP relaxation is
\[
\max_{x_0\in P_0}x_0(U),\qquad
P_0:=\{x_0\in[0,1]^{|V_0|}\mid\forall e=\{v_i, v_j\}\in E:\ x_0(v_i)+x_0(v_j)+x_0(s_e)=1\}.
\]

\statement{proposition}{proposition:clique}{The clique inequality from a single Clause Cut}
With the one-hot variant \eqref{equation:one-hot}, Algorithm~\ref{algorithm:finite} derives $x_0(U)\leq1$ in one iteration using the naive Clause Cut of Proposition~\ref{proposition:existence}.
Moreover, $\operatorname{rank}_{\mathcal E_{\mathrm{naive}}}(P_0)=1$.

\lead{Proof.} Summing the edge inequalities gives $x_0(U)\leq n/2$, with equality only at $\bar x_0(v)=1/2$ for all $v\in U$.
For $C:=\mathfrak L_0(\bar x_0)=\{s_e\mid e\in E\}$ we thus obtain the Clause Cut
\[
x_0(C)=\sum_{e=\{v_i, v_j\}\in E}(1-x_0(v_i)-x_0(v_j))=m-(n-1)x_0(U)\geq1.
\tag{5}\label{equation:edge-sum}
\]
As $x_0(U)\in\{0,1\}$ on $\mathcal S_0$, we have $s_C(x_0)\in\{m-1,m-n\}$.
Step~4 of Algorithm~\ref{algorithm:finite} thus fixes all slack bits in \eqref{equation:one-hot} except $h_{m-1}$ and $h_{m-n}$ to zero.
Hence,
\[
s_C(x_0)\overset{(3)}{\geq}m-n
\overset{(5)}{\iff}x_0(U)\leq1.
\]
Together with $x_0|_U\geq0$ this describes the simplex spanned by the incidence vectors of the stable sets.
As the edge slacks are affine in $x_0|_U$, the rank follows.~$\square$

By \href{https://edocs.tib.eu/files/e01fn13/737680792.pdf\#page=6}{Holm, Torres and Wagler}~\cite[Lemma~1]{holm} the clique inequality has CG rank $\lceil\log_2(n-1)\rceil$ with respect to $\operatorname{proj}_U P_0$.
The same holds for $P_0$, as for integral coefficients the substitution $x_0(s_e)=1-x_0(v_i)-x_0(v_j)$ for $e=\{v_i, v_j\}\in E$ shifts the right-hand side by an integer and thus commutes with rounding.
Hence, for each $r\in\mathbb N_0$,
\[
n>2^r+1
\implies
\operatorname{proj}_{V_0}\mathcal E_{\mathrm{naive}}(P_0)
=\operatorname{conv}(\mathcal S_0)
\subsetneq\operatorname{CG}^r(P_0).
\]

\subsection{Strict Separation of the Closures}\label{section:separation}

Let us again consider the maximum stable set problem on the complete graph $K_n=(U,E)$ as in Section~\ref{section:clique}.
For $n\geq4$ let
\[
U:=\{v_1,\ldots,v_n\},\qquad E:=\{\{v_i, v_j\}\mid 1\leq i<j\leq n\},\qquad
V_0:=U\cup\{s_e\mid e\in E\}.
\]
At the optimal solution $\bar x_0$ of the LP relaxation $P_0$ we have
\[
\forall v\in U:\ \bar x_0(v)=1/2,\qquad
\forall e=\{v_i, v_j\}\in E:\ \bar x_0(s_e)=1-\bar x_0(v_i)-\bar x_0(v_j)=0.
\]
Do we need all edge slacks in the naive Clause Cut $\sum_{e\in E}x_0(s_e)\geq1$ of Proposition~\ref{proposition:clique} to cut off $\bar x_0$?
Let $e,f\in E$ be disjoint.
As no stable set meets both edges, we already obtain the Clause Cut
\[
x_0(s_e)+x_0(s_f)\geq1\iff x_0(e\cup f)\leq1.
\]
More generally, for a fractional basic feasible solution $\bar x_t$ of $P_t$ and $C\subseteq\mathfrak L_0(\bar x_t)$ with $\varphi_t\models C$ we have
\[
\bar x_t(C)=0,\qquad
\forall x_t\in P_t:\quad x_t(C)\leq x_t(\mathfrak L_0(\bar x_t)).
\]
We may thus strengthen the naive Clause Cut by removing literals.
In Proposition~\ref{proposition:clique}, however, we obtained $x_0(U)\leq1$ by fixing slack bits of the naive Clause Cut in Step~4 of Algorithm~\ref{algorithm:finite}.
Does strengthening the Clause Cut also strengthen the closure?

Let $C\subseteq\mathfrak L(V_t)$.
We call $\{\neg l\mid l\in C\}$ an \emph{unsatisfiable core} of $\varphi_t$ iff
\[
\left(\varphi_t\land\bigwedge_{l\in C}\neg l\right)\in\mathrm{UNSAT}.
\]
We call this unsatisfiable core \emph{irreducible} iff
\[
\forall l\in C:\quad
\left(\varphi_t\land\bigwedge_{l'\in C\setminus\{l\}}\neg l'\right)\in\mathrm{SAT}.
\]
Let us compare two choices of $\mathcal C_t(\bar x_t)$ in Definition~\ref{definition:closure}.
For $\mathcal E_{\mathrm{naive}}$ we have $\mathcal C_t(\bar x_t)=\{\mathfrak L_0(\bar x_t)\}$.
For $\mathcal E_{\mathrm{irr}}$ we consider all irreducible cores contained in $\mathfrak L_1(\bar x_t)$.
As
\[
\{\neg l\mid l\in C\}\subseteq\mathfrak L_1(\bar x_t)
\iff C\subseteq\mathfrak L_0(\bar x_t),
\]
we obtain by Definition~\ref{definition:cuts}
\[
\mathcal C_t(\bar x_t):=
\left\{C\subseteq\mathfrak L_0(\bar x_t)\ \middle|\,
\begin{aligned}
&\varphi_t\models C\\
&\forall l\in C:\ \varphi_t\not\models (C\setminus\{l\})
\end{aligned}
\right\}.
\]
This family is nonempty by Proposition~\ref{proposition:existence} and finiteness of $\mathfrak L_0(\bar x_t)$.

\statement{proposition}{proposition:irreducible}{Clique inequalities from irreducible cores}
For $K_n$, $n\geq5$, and the one-hot variant \eqref{equation:one-hot},
\[
\begin{aligned}
\operatorname{proj}_{V_0}\mathcal E_{\mathrm{naive}}(P_0)
&=\operatorname{conv}(\mathcal S_0)\\
&\subsetneq\operatorname{proj}_{V_0}\mathcal E_{\mathrm{irr}}(P_0)\\
&=\{x_0\in P_0\mid\forall W\subseteq U:\ |W|=4\implies x_0(W)\leq1\}.
\end{aligned}
\]
\lead{Proof.} Which irreducible cores do we obtain at $\bar x_0$?
We have $\mathfrak L_1(\bar x_0)=\{\neg s_e\mid e\in E\}$.
Each assumption $\neg s_e$ requires the stable set to meet $e$.
As every nonempty stable set is a singleton, we have for $\emptyset\neq F\subseteq E$
\[
\varphi_0\models\{s_e\mid e\in F\}
\iff \bigcap_{e\in F}e=\emptyset.
\]
Let $F$ be inclusion-minimal with empty intersection.
If $e,f\in F$ are disjoint, $F=\{e,f\}$.
Otherwise choose $\{u,v\},\{u,w\}\in F$ with $v\neq w$.
An edge omitting $u$ must meet both, hence equals $\{v,w\}$.
By minimality $F$ is this triangle.

Can we obtain further irreducible cores at another fractional basic feasible solution $\hat x_0$ of $P_0$?
As a node of value one would force all other nodes to zero, we have
\[
\forall e=\{v_i, v_j\}\in E:\quad
\hat x_0(s_e)=0\implies\hat x_0(v_i)>0\ \land\ \hat x_0(v_j)>0.
\]
The remaining assumptions in $\mathfrak L_1(\hat x_0)$, i.e., those of the form $\neg v$ or $s_e$, only exclude nodes of value zero.
They cannot exclude a common endpoint or, in the absence of assumptions $\neg s_e$, the empty set.
Hence $\mathcal C_0=\mathcal C_0(\bar x_0)$.

Let $F$ thus consist of two disjoint edges or the three edges of a triangle.
Put $C:=\{s_e\mid e\in F\}$, $k:=|C|$ and $W:=\bigcup_{e\in F}e$.
Each node of $W$ belongs to $k-1$ edges of $F$, so
\[
s_C(x_0)=\sum_{e=\{v_i, v_j\}\in F}(1-x_0(v_i)-x_0(v_j))-1=(k-1)(1-x_0(W)).
\]
As $x_0(W)\in\{0,1\}$ on $\mathcal S_0$, Step~4 of Algorithm~\ref{algorithm:finite} fixes all slack bits in \eqref{equation:one-hot} except $h_0$ and $h_{k-1}$ to zero.
Hence,
\[
h_{k-1}=1-x_0(W),\qquad h_0=x_0(W).
\tag{6}\label{equation:remaining}
\]
Thus,
\[
\forall x_0\in\operatorname{proj}_{V_0}\mathcal E_{\mathrm{irr}}(P_0)\ \forall W\subseteq U:\quad
|W|\in\{3,4\}\implies x_0(W)\leq1.
\]
Conversely, let $x_0\in P_0$ with
\[
\forall W\subseteq U:\quad |W|=4\implies x_0(W)\leq1.
\]
For $W\subseteq U$ with $|W|=3$ choose $v\in U\setminus W$.
Then
\[
x_0(W)\leq x_0(W\cup\{v\})\leq1.
\]
Hence, \eqref{equation:remaining} assigns all remaining slack bits values in $[0,1]$.
Every substitution in Step~4 of Algorithm~\ref{algorithm:finite} equates two affine functions of the node variables agreeing at the incidence vectors of the empty set and all singletons.
As these affinely span $\mathbb R^n$, all substitutions hold at $x_0|_U$.

Finally, for $x_0\in P_0$ with $\forall v\in U:\ x_0(v)=1/4$ we have
\[
\forall W\subseteq U:\quad |W|=4\implies x_0(W)=1<\frac n4=x_0(U).
\]
Proposition~\ref{proposition:clique} thus yields strict inclusion.~$\square$

Do we obtain the clique inequality $x_0(U)\leq1$ in the second closure on $K_5$?
Let $P_1:=\mathcal E_{\mathrm{irr}}(P_0)$.
For each $v\in U$, two disjoint edges covering $U\setminus\{v\}$ yield by \eqref{equation:remaining} a literal $l_v\in\mathfrak L(V_1)$ representing $h_1$, with
\[
\forall x_1\in P_1:\qquad x_1(l_v)=1-x_1(U\setminus\{v\}).
\]
Setting all five literals to zero forces $x_1(v)=x_1(U)-1=1/4$ for all $v$.
The edge equalities and \eqref{equation:remaining} determine the remaining variables uniquely, giving a fractional basic feasible solution.

No stable set fulfills all five assumptions $\neg l_v$.
Removing $\neg l_v$ admits the singleton $\{v\}$.
Thus the core is irreducible and the second round gives
\[
\sum_{v\in U}x_1(l_v)\geq1
\iff 5-4x_1(U)\geq1
\iff x_1(U)\leq1.
\]
Hence on $K_5$,
\[
\operatorname{rank}_{\mathcal E_{\mathrm{naive}}}(P_0)=1,\qquad
\operatorname{rank}_{\mathcal E_{\mathrm{irr}}}(P_0)=2.
\]

\section{Achieving strict improvement of the LP bound}\label{section:improvement}

Suppose we cut off $\bar x_t$ in Step~2 of Algorithm~\ref{algorithm:finite}.
If another optimal solution of the LP relaxation has an extension to $P_{t+1}$, the LP bound remains unchanged.
Following Katsirelos~\cite[\href{https://drops.dagstuhl.de/storage/00lipics/lipics-vol341-sat2025/LIPIcs.SAT.2025.17/LIPIcs.SAT.2025.17.pdf\#page=8}{Algorithm 2}]{katsirelos}, we use the dual variables to select the assumptions so that each Clause Cut strictly improves the LP bound.

Let us write the LP relaxation in Step~1 of Algorithm~\ref{algorithm:finite} as
\[
\begin{aligned}
\min_{x_t}\quad &c_t^\top x_t\\
\text{s.t.}\quad &A_t x_t=b_t,\\
&\forall v\in V_t:\quad x_t(v)\geq0,\qquad x_t(\neg v)=1-x_t(v)\geq0.
\end{aligned}
\tag{7}\label{equation:primal}
\]
Let $m_t$ denote the number of rows of $A_t$.
Denoting by $\lambda_t$ the vector of dual variables of $A_t x_t=b_t$ and by $\pi_l$ the dual variable of $x_t(l)\geq0$ for each $l\in\mathfrak L(V_t)$, we obtain the dual problem
\[
\begin{aligned}
\max_{\lambda_t,\pi}\quad &b_t^\top\lambda_t-\sum_{v\in V_t}\pi_{\neg v}\\
\text{s.t.}\quad &A_t^\top\lambda_t+(\pi_v-\pi_{\neg v})_{v\in V_t}=c_t,\\
&\lambda_t\in\mathbb R^{m_t},\qquad \pi\in\mathbb R_{\geq0}^{\mathfrak L(V_t)}.
\end{aligned}
\tag{8}\label{equation:dual}
\]

\algorithmheading{algorithm:dual}{An Algorithm using Dual Solutions}
Proceed as in Algorithm~\ref{algorithm:finite} with the following changes to Steps~1 and 2.

\step{1} If $P_t=\emptyset$, return \textbf{infeasible}.
Otherwise, choose a basis which is both primal and dual feasible.
Let $\bar x_t$ and $(\lambda_t,\pi)$ be the corresponding optimal solutions of \eqref{equation:primal} and \eqref{equation:dual}, respectively.
Put
\[
C:=\{l\in\mathfrak L(V_t)\mid\pi_l>0\}.
\]
\step{2a} If $\bar x_t\in\mathbb B^{|V_t|}$, return $\bar x_t|_{V_0}$.

\step{2b} Supply $\{\neg l\mid l\in C\}$ to the SAT solver as assumptions.
If the solver returns a satisfying assignment $\hat x_t$ of $\varphi_t$ fulfilling these assumptions, return $\hat x_t|_{V_0}$.

\step{2c} Let $\{\neg l\mid l\in C_t\}$ with $C_t\subseteq C$ be the unsatisfiable core returned in Step~2b.
If $C_t=\emptyset$, return \textbf{infeasible}.
Otherwise, choose the Clause Cut $x_t(C_t)\geq1$.

\finishsteps

\statement{proposition}{proposition:improvement}{Strict improvement of the LP bound}
Theorem~\ref{theorem:convergence} holds for Algorithm~\ref{algorithm:dual} as well.
Moreover, for any two consecutive problems $I_t$ and $I_{t+1}$ obtained in Algorithm~\ref{algorithm:dual} we have
\[
P_{t+1}\neq\emptyset
\implies
\min_{x_{t+1}\in P_{t+1}}c_{t+1}^\top x_{t+1}
>\min_{x_t\in P_t}c_t^\top x_t.
\]
\lead{Proof.} As $P_t$ is bounded, the basis required in Step~1 exists whenever $P_t\neq\emptyset$ (cf. \href{https://raw.githubusercontent.com/jon77lee/JLee_LinearOptimizationBook/master/JLee.4.0.pdf\#page=66}{Lee}~\cite[Theorem~5.1]{lee}).
By \href{https://drops.dagstuhl.de/storage/00lipics/lipics-vol341-sat2025/LIPIcs.SAT.2025.17/LIPIcs.SAT.2025.17.pdf\#page=5}{Katsirelos}~\cite[Theorem~1]{katsirelos} and strong duality we have
\[
\forall x_t\in P_t:\qquad
c_t^\top x_t-c_t^\top\bar x_t
=c_t^\top x_t-b_t^\top\lambda_t+\sum_{v\in V_t}\pi_{\neg v}
=\sum_{l\in C}\pi_l x_t(l).
\]
Hence,
\[
\{x_t\in P_t\mid x_t(C)=0\}
=\arg\min_{x_t\in P_t}c_t^\top x_t.
\tag{9}\label{equation:optimal-face}
\]
For convergence, as all variables of $\hat x_t$ are at their bounds, we could thus have chosen $\bar x_t:=\hat x_t$ in Step~1 of Algorithm~\ref{algorithm:finite}.
In the case of an unsatisfiable core we have $\varphi_t\models C_t$ and $C_t\subseteq C\subseteq\mathfrak L_0(\bar x_t)$.
Finite convergence and exactness thus follow from Theorem~\ref{theorem:convergence}.

As in the proof of Proposition~\ref{proposition:rank-increase} we obtain for each $x_{t+1}=(x_t^\top,y_t^\top)^\top\in P_{t+1}$
\[
1\leq x_t(C_t)\leq x_t(C)
\overset{(9)}{\implies}
c_{t+1}^\top x_{t+1}=c_t^\top x_t>c_t^\top\bar x_t.
\qquad\square
\]

\section{Relation to \texorpdfstring{$\mathrm{OL}^{3}\mathrm{P}$}{OL³P}}\label{section:relation}

In Section~\ref{section:improvement} we adopted Katsirelos's choice of assumptions to guarantee that each Clause Cut strictly improves the LP bound.
In this section we call an integral assignment \emph{satisfying} if it satisfies the hard clauses and the encodings of all counting variables introduced so far.
We do not require it to fulfill the assumptions supplied to the SAT solver.

Let us return to the maximum stable set problem on $K_n=(U,E)$, $n\geq3$, as in Section~\ref{section:clique}.
The argument of Proposition~\ref{proposition:clique} also applies to $\mathrm{OL}^{3}\mathrm{P}$ with all edge inequalities seeded as in~\cite[\href{https://drops.dagstuhl.de/storage/00lipics/lipics-vol341-sat2025/LIPIcs.SAT.2025.17/LIPIcs.SAT.2025.17.pdf\#page=9}{Section 3.1}]{katsirelos} if we fix constant counting variables as in Step~4 of Algorithm~\ref{algorithm:finite}.

For each $e=\{v_i,v_j\}\in E$ let $o_2^e$ and $e_2^e$ denote the counting variables of the edge clause $(\neg v_i\lor\neg v_j)$.
Put $s_e:=o_2^e$ and let $V_0:=U\cup\{s_e\mid e\in E\}$ as in Section~\ref{section:clique}.
For an assignment $x$ to the extended set of variables put $x_0:=x|_{V_0}$.
In the LP we have
\[
\forall e=\{v_i,v_j\}\in E:\qquad x(s_e)=x(e_2^e)=1-x(v_i)-x(v_j).
\]
Summing the edge equalities gives, for $C:=\{s_e\mid e\in E\}$,
\[
n-x_0(U)\overset{(5)}{=}\frac n2+\frac{x_0(C)}{n-1}.
\]
As $\bar x_0(C)=0$, we attain the lower bound $n/2$ by extending $\bar x_0$ with $x(e_2^e)=0$ for all $e\in E$.
The above identity thus gives an optimal dual solution with
\[
\forall e\in E:\qquad \pi_{s_e}=\frac1{n-1}>0.
\]
Hence, we may supply all assumptions $\neg s_e$, $e\in E$, to the SAT solver and choose $\{\neg s_e\mid e\in E\}$ as the first unsatisfiable core.
For this core $\mathrm{OL}^{3}\mathrm{P}$ introduces the counting variables $o_j$ and $e_j$, $2\leq j\leq m$, where $m:=|E|$.
For every satisfying assignment $x$ we have
\[
\forall j\in\{2,\ldots,m\}:\qquad x(o_j)=1\iff x_0(C)\geq j.
\]
As $x_0\in\mathcal S_0$ and thus $x_0(C)\geq m-n+1$ for every such $x$, we may fix $o_j$ to one for $2\leq j\leq m-n+1$.
In the LP we obtain
\[
x_0(C)=1+\sum_{j=2}^m x(o_j)\geq m-n+1
\overset{(5)}{\iff}x_0(U)\leq1.
\]
Further, in the proof of~\cite[\href{https://drops.dagstuhl.de/storage/00lipics/lipics-vol341-sat2025/LIPIcs.SAT.2025.17/LIPIcs.SAT.2025.17.pdf\#page=8}{Theorem 5}]{katsirelos}, it is concluded that strict improvement of the LP bound implies finite termination whenever the optimum is finite.
As the LP bounds need not be integral even if all weights are one, the question arises whether they may form a strictly increasing sequence converging to a value strictly smaller than the optimum.

\statement{proposition}{proposition:nontermination}{A nonterminating run of $\mathrm{OL}^{3}\mathrm{P}$}
For the minimum vertex cover problem on $K_4$ there is an infinite run of \href{https://drops.dagstuhl.de/storage/00lipics/lipics-vol341-sat2025/LIPIcs.SAT.2025.17/LIPIcs.SAT.2025.17.pdf\#page=8}{Algorithm 2 of Katsirelos} in which the LP bounds increase strictly towards two, whereas the integral optimum is three.

\lead{Proof.} Let us return to Proposition~\ref{proposition:clique} with $n=4$.
For an assignment $x$ to the variables of the current iteration put $X:=x(U)$.
By the hard clauses $(\neg v_i\lor\neg v_j)$, $1\leq i<j\leq4$, we may choose at most one node.
With the soft clauses $(v_j)$, $1\leq j\leq4$, of weight one we thus minimize $4-X$, the size of the complementary vertex cover.

For the $i$-th unsatisfiable core $K^{(i)}$, starting with $i=0$, put
\[
k_i:=|K^{(i)}|,\qquad C_i:=\{\neg l\mid l\in K^{(i)}\},\qquad T_i:=x(C_i).
\]
Without seeding, the initial LP minimizes $4-X$ subject only to the variable bounds.
Hence, we may choose $K^{(0)}:=U$ and obtain $k_0=4$ and $T_0=4-X$.

For $2\leq j\leq k_i$, $\mathrm{OL}^{3}\mathrm{P}$ introduces the counting variables $o_j^i$ and $e_j^i$ in the SAT solver so that for every satisfying assignment $x$ we have
\[
\begin{aligned}
x(o_j^i)=1&\iff T_i\geq j,\\
x(e_j^i)=1&\iff T_i=j.
\end{aligned}
\]
The corresponding equalities in the LP are~\cite[\href{https://drops.dagstuhl.de/storage/00lipics/lipics-vol341-sat2025/LIPIcs.SAT.2025.17/LIPIcs.SAT.2025.17.pdf\#page=6}{(3)--(5)}]{katsirelos}
\[
\begin{aligned}
T_i-\sum_{j=2}^{k_i}x(o_j^i)&=1,\\
x(o_j^i)-x(o_{j+1}^i)-x(e_j^i)&=0\qquad(2\leq j<k_i),\\
x(o_{k_i}^i)-x(e_{k_i}^i)&=0.
\end{aligned}
\]
To obtain the one-hot variant \eqref{equation:one-hot} for $C_i$, extend $x$ to the slack bits $h_0^i,\ldots,h_{k_i-1}^i$ by putting
\[
x(h_0^i):=1-x(o_2^i),\qquad x(h_{j-1}^i):=x(e_j^i)\qquad(2\leq j\leq k_i).
\]
Indeed, the LP equalities yield
\[
\sum_{j=0}^{k_i-1}x(h_j^i)=1,\qquad
\sum_{j=0}^{k_i-1}j\,x(h_j^i)=\sum_{j=2}^{k_i}x(o_j^i)=T_i-1=s_{C_i}(x).
\]
For each $i\geq0$ put
\[
K^{(i+1)}:=\{\neg o_2^i,\neg e_2^i,\neg o_3^i\}.
\]
By the LP equality for $j=2$ we have
\[
T_{i+1}=x(o_2^i)+x(e_2^i)+x(o_3^i)=2x(o_2^i).
\]
Let $t\in\mathbb N_0$.
After adding the first $t$ Clause Cuts we have introduced the counting variables $o_j^i$ and $e_j^i$ for $0\leq i<t$ and $2\leq j\leq k_i$.
As $C_t$ contains only literals of variables already present, $T_t=x(C_t)$ is defined as well.
Since $T_0\geq3$ on every stable set, we obtain by induction for every satisfying assignment $x$
\[
\forall i\in\mathbb N_0,\ i<t:\qquad x(o_2^i)=1\quad\text{and thus}\quad T_{i+1}=2.
\]
Hence, $K^{(t)}$ is an unsatisfiable core.

Can we choose an optimal dual solution such that the assumptions supplied to the SAT solver contain $K^{(t)}$?
For $0\leq i<t$ put $R_i:=\sum_{j=3}^{k_i}x(o_j^i)$.
In the LP we have
\[
T_i=1+x(o_2^i)+R_i=1+\frac12 T_{i+1}+R_i.
\]
For $0\leq i<t$ we multiply the first LP equality of $K^{(i)}$ and the one for $j=2$ by $2^{-i}$ and $2^{-i-1}$, respectively.
Summing over the first $t$ cores yields
\[
T_0=L_t+2^{-t}T_t+\sum_{i=0}^{t-1}2^{-i}R_i,\qquad
L_t:=2(1-2^{-t}).
\tag{10}\label{equation:bound}
\]
Set the remaining equality multipliers to zero.
In the notation of Section~\ref{section:improvement}, let $\pi_l$ be the coefficient of $x(l)$ on the right-hand side of \eqref{equation:bound} after writing $T_t$ and $R_0,\ldots,R_{t-1}$ as sums of literal values and collecting like terms.
As all $\pi_l$ are nonnegative, we obtain a dual feasible solution.
For the objective $-X$ its value in \eqref{equation:dual} is $L_t-4$.
Retaining the constant term $4$ in both objectives thus gives the lower bound $L_t$ for $4-X$.
We attain this bound by setting
\[
x(v_j)=1-\frac{L_t}4\quad(1\leq j\leq4),\qquad
x(o_2^i)=x(e_2^i)=1-2^{i+1-t}\quad(0\leq i<t)
\]
and all other counting variables to zero, as then $2x(o_2^i)=1+x(o_2^{i+1})$ for $0\leq i<t-1$.

Hence, the dual solution is optimal.
As $T_t=x(C_t)$ occurs with positive coefficient in \eqref{equation:bound}, we have
\[
C_t\subseteq\{l\mid\pi_l>0\}.
\]
The SAT solver may thus return $K^{(t)}$ as the next unsatisfiable core.
As $L_t\nearrow2<3$, the assertion follows.~$\square$

None of the unsatisfiable cores $K^{(i)}$ chosen in this counterexample to the completeness claim in~\cite[Theorem~5]{katsirelos} is irreducible.
Moreover, the optimal dual solutions chosen for $t\geq1$ are nonbasic.
Indeed, as $o_2^{t-1}$, $e_2^{t-1}$ and $o_3^{t-1}$ all have positive reduced costs, we may vary the multiplier of $x(o_2^{t-1})-x(o_3^{t-1})-x(e_2^{t-1})=0$ slightly in either direction and adjust the three corresponding bound multipliers without losing dual feasibility or changing the objective value.
Algorithm~2 of~\cite{katsirelos} permits these choices.
Whether the implementations evaluated in~\cite[\href{https://drops.dagstuhl.de/storage/00lipics/lipics-vol341-sat2025/LIPIcs.SAT.2025.17/LIPIcs.SAT.2025.17.pdf\#page=11}{Section 4}]{katsirelos} make them is a separate question.

\lead{Seeding all edge inequalities.} Let us now seed all six edge inequalities of $K_4$.
As at the beginning of this section, we may choose $K^{(0)}:=\{\neg s_e\mid e\in E\}$.
We now have $k_0=6$ and
\[
T_0=\sum_{e\in E}x(s_e)\overset{(5)}{=}6-3X,\qquad
4-X=2+\frac{T_0}3.
\]
Again $T_0\geq3$ on every stable set.
Substituting \eqref{equation:bound} into $4-X=2+T_0/3$ leaves the coefficient of $T_t$ positive and yields the LP bounds
\[
2+\frac{L_t}3\nearrow\frac83<3.
\]
We attain these bounds with $x(s_e)=x(e_2^e)=L_t/6$ for all $e\in E$, $x(v)=(1-L_t/6)/2$ for all $v\in U$ and the counting variables of the cores $K^{(i)}$, $0\leq i<t$, as in the proof of Proposition~\ref{proposition:nontermination}.

What would happen if we fixed constant counting variables as in Step~4 of Algorithm~\ref{algorithm:finite}?
In both runs on $K_4$, every satisfying assignment $x$ after $t$ Clause Cuts fulfills $x(o_2^i)=1$ for $0\leq i<t$.
After two Clause Cuts, however, the above LP solution has $x(o_2^0)=1/2$ and $x(o_2^1)=0$.
In fact, fixing $o_2^0$ and $o_3^0$ to one already gives $T_0\geq3$ after the first Clause Cut.
With all edge inequalities seeded this yields $T_0=6-3X\geq3$, i.e., $X\leq1$.

\section{Conclusion}\label{section:conclusion}

We have shown that for a Boolean optimization problem in standard equality form the Dantzig cut at any fractional basic feasible solution is a Clause Cut.
By encoding the slack of each Clause Cut in binary variables, we retain this form and can use the slack bits in subsequent Clause Cuts.

Each slack bit represents a Boolean function on $\mathcal S_0$.
Identifying slack bits that coincide on all feasible assignments thus bounds the number of variables and hence the rank of the constraint matrix.
As each separating Clause Cut strictly increases this rank unless it renders the LP relaxation infeasible, we obtain a finite, exact cutting-plane algorithm.

The naive Clause Cut has CG rank one with respect to the current LP relaxation.
For the maximum stable set problem on $K_n$, $n\geq3$, fixing its constant slack bits in the one-hot variant \eqref{equation:one-hot} yields the clique inequality of CG rank $\lceil\log_2(n-1)\rceil$ in a single iteration.
For $n\geq5$, even the first closure obtained from all irreducible cores fails to imply this inequality.
Strengthening the Clause Cut may thus weaken the closure.

Following Katsirelos~\cite{katsirelos}, we proposed a finite, exact algorithm that uses an optimal dual solution to select the assumptions for the SAT solver so that each Clause Cut strictly improves the LP bound whenever $P_{t+1}\neq\emptyset$.
Strict improvement alone, however, does not imply finite termination.
For the minimum vertex cover problem on $K_4$, we have exhibited a run of $\mathrm{OL}^{3}\mathrm{P}$ in which the LP bounds increase strictly towards two, whereas the integral optimum is three.
In this example, fixing two constant counting variables already yields an LP bound of three after the first Clause Cut.

\needspace{5\baselineskip}
\pdfbookmark[1]{References}{references}
\bibliographystyle{manuscript}
\bibliography{references}
\end{document}